\documentclass[12pt,reqno]{amsart}
\usepackage{amsmath,amsthm,amssymb,amsfonts,amscd}
\usepackage{mathrsfs}%mathtools
\usepackage{bbm}
\usepackage{bbding}
\usepackage{graphicx,latexsym}
\usepackage{hyperref}\hypersetup{colorlinks=true, linkcolor=black}
\usepackage{geometry}
\usepackage{color}
\usepackage{xcolor}
\usepackage{picture,epic}
\usepackage{tikz}

\numberwithin{equation}{section}

\theoremstyle{plain}
\newtheorem{theorem}{Theorem}[section]
\newtheorem{lemma}[theorem]{Lemma}
\newtheorem{corollary}[theorem]{Corollary}
\newtheorem{proposition}[theorem]{Proposition}

\theoremstyle{definition}
\theoremstyle{remark}
\newtheorem{remark}[theorem]{Remark}

\renewcommand{\Im}{\operatorname{Im}}

\newcommand{\supp}{\operatorname{supp}}

\newcommand{\SL}{\operatorname{SL}}

\newcommand{\dd}{\mathrm{d}}

\newcommand{\dist}{\operatorname{dist}}
\makeatletter
\def\@tocline#1#2#3#4#5#6#7{\relax
	\ifnum #1>\c@tocdepth % then omit
	\else
	\par \addpenalty\@secpenalty\addvspace{#2}%
	\begingroup \hyphenpenalty\@M
	\@ifempty{#4}{%
		\@tempdima\csname r@tocindent\number#1\endcsname\relax
	}{%
		\@tempdima#4\relax
	}%
	\parindent\z@ \leftskip#3\relax \advance\leftskip\@tempdima\relax
	\rightskip\@pnumwidth plus4em \parfillskip-\@pnumwidth
	#5\leavevmode\hskip-\@tempdima
	\ifcase #1
	\or\or \hskip 1em \or \hskip 2em \else \hskip 3em \fi%
	#6\nobreak\relax
	\hfill\hbox to\@pnumwidth{\@tocpagenum{#7}}\par% <---- \dotfill -> \hfill
	\nobreak
	\endgroup
	\fi}
\makeatother

\title{Beyond quantum unique ergodicity: the level aspect}
\author{Chengliang Guo}
\address{Mathematical Research Center \\ Shandong University \\ Jinan \\Shandong 250100 \\China}
\email{chengliang.guo@mail.sdu.edu.cn}
\author{Yunjian Peng}
\address{Data Science Institute\\ Shandong University \\ Jinan \\Shandong 250100 \\China}
\email{yunjian.peng@sdu.edu.cn}
\date{}

\thanks{This work was supported by the Key R\&D Program of Shandong Province, China (No. 2026ZLYS01).}

\begin{document}
	\begin{abstract}
We strengthen the QUE in the level aspect formulated by Kowalski--Michel--VanderKam from weak convergence of pushforward mass measures to locally uniform convergence of pushforward mass densities. The qualitative result follows from qualitative QUE and uniform local derivative bounds. By combining these bounds with effective QUE and approximate identities, we also obtain a quantitative version.
	\end{abstract}
	\maketitle
	
	\section{Introduction}
	In the study of value distribution of automorphic forms, Rudnick and Sarnak \cite{RS-QUE} proposed the Quantum Unique Ergodicity (QUE) conjecture which concerns the equidistribution of the $L^2$-mass of Maass forms with large spectral parameters. %Kowalski--Michel--VanderKam \cite{K-M-V-Rankin-Selberg-level-aspect} formulated an arithmetic generalization known as QUE in the level aspect.
	
	In this note, we consider the analogous problem in the
	level aspect, focusing on the mass distribution of
	holomorphic newforms of fixed weight as the level
	tends to infinity.
	
	Let $\mathbb H$ denote the upper half-plane, equipped with the hyperbolic area element $\dd \mu z = \frac{\dd x\dd y}{y^2}$. Define $
	\Gamma_0(q):=
	\left\{
	\begin{pmatrix}
		a & b\\
		c & d
	\end{pmatrix}
	\in \mathrm{SL}_2(\mathbb{Z})
	:\ c\equiv 0\pmod{q}
	\right\}
	$ and $\Gamma_0(1) = \SL_2(\mathbb{Z})$. Define $Y_{0}(q) = \Gamma_0(q)\backslash\mathbb{H}$, and let
	\[
	\pi_q:Y_0(q)\longrightarrow Y_0(1)
	\]
	be the natural projection. Fix an even integer $k\geq2$.
	For a holomorphic newform $f$ of weight $k$, level $q$,
	and trivial nebentypus, normalized by $\int_{Y_0(q)}y^k|f(z)|^2\dd\mu z=1$, we consider the probability measure $\mu_f$ defined by $\dd\mu_f z=y^k|f(z)|^2\dd\mu z$. %Kowalski--Michel--VanderKam \cite{K-M-V-Rankin-Selberg-level-aspect} formulated an arithmetic generalization known as QUE in the level aspect:
	%\begin{equation}
	%	(\pi_q)_*\mu_f \rightharpoonup\frac{3}{\pi}\mu, \quad \text{as}\; q \rightarrow +\infty.
	%\end{equation}
	%where $(\pi_q)_*\mu_f$ denotes the pushforward of $\mu_f$.

	Kowalski--Michel--VanderKam
	\cite{K-M-V-Rankin-Selberg-level-aspect}
	formulated QUE in the level aspect as the weak convergence
	\begin{equation}\label{KMV QUE}
		(\pi_q)_*\mu_f
		\rightharpoonup \frac{3}{\pi}\mu,
		\quad \text{as } q\to+\infty,
	\end{equation}
	where $(\pi_q)_*\mu_f$ denotes the pushforward of $\mu_f$.
	Nelson \cite{Nelson-QUE-level} established this conjecture
	for holomorphic newforms of squarefree levels, and
	Nelson--Pitale--Saha
	\cite{Nelson-Pitale-Saha-QUE-level}
	extended the result to general levels.

Define the pushforward mass density
associated with $f$ by
\begin{equation}\label{Kf}
	K_f(z)=
	\sum_{\gamma\in\Gamma_0(q)\backslash\Gamma_0(1)}
	(\Im\gamma z)^k|f(\gamma z)|^2.
\end{equation}
The function $K_f$ is $\Gamma_0(1)$-invariant and satisfies
\begin{equation}
	(\pi_q)_*\mu_f=K_f\mu.
\end{equation}
Then QUE in the level aspect is equivalent to the weak convergence
\begin{equation}\label{QUE convergence}
	K_f\mu \rightharpoonup\frac{3}{\pi}\mu, \quad \text{as}\; q \rightarrow +\infty.
\end{equation}
%Nelson \cite{Nelson-QUE-level} established the QUE for holomorphic newforms of squarefree levels and Nelson--Pitale--Saha
%\cite{Nelson-Pitale-Saha-QUE-level}
%extended the result to general levels.

In this note, we show that the weak convergence
\eqref{QUE convergence} can be strengthened to locally
uniform convergence of the densities $K_f$.

The key observation is that $K_f$ satisfies uniform
local derivative bounds, independent of the level.
Combining these bounds with qualitative QUE \eqref{QUE convergence}, we obtain
the following result by a soft argument.
		\begin{theorem}\label{Theorem effective strong convergence qualitative}Let $q\geq 1$ be an integer, and let $k\geq 2$ be
			a fixed even integer. Let $f$ be a holomorphic newform
			of weight $k$, level $q$, and trivial nebentypus,
			normalized by $\int_{Y_{0}(q)}y^{k}|f(z)|^2\dd\mu z = 1$. Let $K_f$ be as in \eqref{Kf}. Let  $\Omega\subset Y_{0}(1)$ be a fixed compact set. Then
		\begin{equation}
		\sup_{z\in\Omega}
		\left|K_f(z)-\frac{3}{\pi}\right|
		\longrightarrow 0
		\end{equation}
		as $q \rightarrow +\infty$.
	\end{theorem}

	The preceding theorem establishes locally uniform
	convergence without providing a rate.
	By combining the uniform local derivative bounds
	with effective QUE and approximate identities,
	we obtain the following quantitative refinement.
\begin{theorem}\label{Theorem effective strong convergence}
	Under the assumptions of
	Theorem~\ref{Theorem effective strong convergence qualitative},
	let $q_0$ be the largest squarefree divisor of $q$.
	Let $\theta\in[0,7/64]$ denote the best bound towards the
	generalized Ramanujan conjecture for Hecke--Maass cusp forms.
	Then, for any $\varepsilon>0$, we have
	\begin{equation}
		\sup_{z\in\Omega}\Big|K_f(z)-\frac{3}{\pi}\Big|
		=O_{\Omega,k,\varepsilon}
		\left(
		\left(\frac{q}{q_0}\right)^{-\alpha+\varepsilon}
		(\log q)^{-\beta+\varepsilon}
		\right)
	\end{equation}
	as $q\to+\infty$.
	Here
	$\alpha=\frac{1}{12}(2\sqrt{3}-3)(1-2\theta)$
	and
	$\beta=\frac{7}{2}-2\sqrt{3}$, as in
	Lemma~\ref{Lemma EQUE}.
\end{theorem}

As an immediate consequence of
Theorem~\ref{Theorem effective strong convergence},
we obtain mass equidistribution against arbitrary
fixed compactly supported finite Radon measures
on $Y_0(1)$.
	\begin{corollary}[Mass equidistribution for compactly supported measures]Under the assumptions of
		Theorem~\ref{Theorem effective strong convergence},
		let $\sigma$ be a fixed finite Radon measure on $Y_0(1)$
		with compact support $\Omega$.
		Then, for any $\varepsilon>0$, we have
		\[
		\int_{\Omega}K_f(z)\dd\sigma(z)
		=
		\frac{3}{\pi}\sigma(\Omega)
		+
		O_{\sigma,k,\varepsilon}\left(\left(\frac{q}{q_0}\right)^{
			-\alpha+\varepsilon}(\log q)^{-\beta +\varepsilon}\right) 
		\]
	as $q \rightarrow +\infty$.
	\end{corollary}

	\textbf{Plan of the paper.} The rest of this paper is organized as follows. In \S~\ref{sec:2}, we establish uniform bounds for $K_{f}$. In \S~\ref{sec:3}, we prove
	Theorem~\ref{Theorem effective strong convergence qualitative}
	by a soft argument. In \S~\ref{sec:4}, we first introduce the classical approximate identities. Then we combine effective QUE, the approximate
	identity, and the uniform estimates to obtain Theorem~\ref{Theorem effective strong convergence}.
	
	\textbf{Notation.} Throughout the paper, $\varepsilon$ is an arbitrarily small positive number; the value of $\varepsilon$ may vary from line to line. As usual, $e(x) = e^{2\pi ix}$. We use the standard Landau and Vinogradov notations \( O(\cdot) \), \( o(\cdot) \), \(\ll\),  \(\gg\), $\asymp$ and $\sim$. Specifically, we express \( X \ll Y \), \( X = O(Y) \), or \( Y \gg X \) when there exists a constant \( C \) such that \( |X| \leq C|Y| \). If the constant $C=C_s$ depends on some object $s$, we write $X=O_s(Y)$. %As \( N \to \infty \), \( X = o(Y) \) indicates that \( |X| \leq c(N)Y \) for some function \( c(N) \) that tends to zero.
	We use \( X \asymp Y \) to denote that $c_1Y\leq X\leq c_2Y$ for some positive constants $c_1, c_2$.

		\section{\label{sec:2}Uniform estimates for $K_{f}(z)$}
In this section, we establish the uniform upper bounds for $K_f(z)$. 

Recall that $K_{f}(z) = \sum\limits_{\gamma \in \Gamma_0(q)\backslash\Gamma_0(1)}(\Im \gamma z)^{k}|f(\gamma z)|^2$. We write $\gamma = \begin{pmatrix}
		a& b\\
		c& d
	\end{pmatrix} \in \Gamma_0(q)\backslash\Gamma_0(1)$. Then
	\[
	(\Im \gamma z)^{k}|f(\gamma z)|^2 = y^{k}\Big|(cz+d)^{-k}f\left(\frac{az+b}{cz+d}\right)\Big|^2.
	\]
	Note that $ (cz+d)^{-k}f\left(\frac{az+b}{cz+d}\right)$ is holomorphic. Let $\dist(z,\omega)$ be the Euclidean distance on \(\mathbb H\).
	
	\begin{lemma}\label{Lemma mean value estimate}Let $\Omega \subset \Omega_{1} \subset \mathbb{H}$ be fixed compact sets satisfying $\dist(\Omega, \partial \Omega_{1})>0$. Let $g$ be holomorphic in $\Omega_{1}$. For any $m \geq 0$, we have
		\begin{equation}
			\sup_{z\in \Omega}|g^{(m)}(z)|^2 \ll_{\Omega, \Omega_1, m}\int_{\Omega_{1}}|g(z)|^2 \dd x\dd y.
		\end{equation}
	\end{lemma}
	\begin{proof}For any $z_0 \in \Omega$, we choose a ball $B(z_0, \delta)$ which is contained in $\Omega_{1}$. Since $g(z)$ is holomorphic, $|g(z)|^2$ is a subharmonic function. By the mean value formula, we get
		\begin{equation}\label{Zero estimate}
			|g(z_0)|^2 \ll \frac{1}{\delta^2}\int_{B(z_0,\delta)}|g(z)|^2 \dd x\dd y \ll_{\Omega, \Omega_1} \int_{\Omega_{1}}|g(z)|^2 \dd x\dd y.
		\end{equation}
		By Cauchy's integral formula,
		\[
		g^{(m)}(z_0) = \frac{m!}{2\pi i}\int_{|\zeta - z_0| = \frac{\delta}{2}}\frac{g(\zeta)}{(\zeta - z_0)^{m+1}} \dd \zeta\ll_{\Omega,\Omega_{1},m} \sup\limits_{z \in B(z_0, \frac{\delta}{2})}|g(z)|%\ll_{\Omega, \Omega_2, j} \int_{\Omega_{2}}|g(z)| \dd x\dd y.
		\]
		%Since $B(w, \frac{\delta}{4})\subset B(z_0, \delta)$ for $\omega\in B(z_0,\frac{\delta}{2})$. By mean value formula, for any $\omega\in B(z_0,\frac{\delta}{2})$, we have 
		%\[
		%|g(\omega)| \ll_{\Omega,\Omega_{1}} \int_{\Omega_{1}}|g(z)|^2 \dd x\dd y.
		%\]
		Then by \eqref{Zero estimate}
		\[
		|g^{(m)}(z_0)|^2 \ll_{\Omega, \Omega_1, m} \int_{\Omega_{1}}|g(z)|^2 \dd x\dd y.
		\]
		
		This completes the proof.
	\end{proof}

	\begin{lemma}\label{Lemma only depending on 1}
		$(i)$ For any fixed compact set $\Omega\subset \mathbb{H}$, there exists a fixed compact set $\Omega_1$ only depending on $\Omega$ such that $\Omega \subset\Omega_{1}$ and $\dist(\Omega, \partial\Omega_1) > 0$.
		
		$(ii)$ For any fixed compact set $\Omega\subset Y_0(1)$, there exists a fixed compact set $\Omega_1$ only depending on $\Omega$ such that $\Omega \subset\Omega_{1}$ and $\dist(\Omega, \partial\Omega_1) > 0$.
	\end{lemma}
	\begin{proof}
Let $\Omega\subset \mathbb{H}$. Let
		\[
		y_\Omega=\min_{z\in\Omega}\Im z>0,
		\qquad
		r_\Omega=\frac12\min\{1,y_\Omega\},
		\]
		and define
		\begin{equation}\label{Omega1}
			\Omega_1(\Omega)
			=
			\left\{z\in\mathbb H:
			\dist(z,\Omega)\leq r_\Omega
			\right\}.
		\end{equation}
		This completes the proof of $(i)$.
		
		Let $\Omega\subset Y_0(1)$ and let $\mathcal F\subset\mathbb H$ denote the standard fundamental
		domain for $\Gamma_0(1)$. Let $\widetilde{\Omega}$ be a fixed compact set of
		representatives of $\Omega$ in $\mathcal F$ 
		(the closure of $\pi ^{-1} (\Omega) \cap \mathcal F$ where $\pi$ is the projection $\mathbb{H}\to Y_0(1)$). Let $\widetilde{\Omega}_1$ be the compact neighborhood of
		$\widetilde{\Omega}$ defined by \eqref{Omega1}, and set
		\[
		\Omega_1(\Omega):=\pi(\widetilde{\Omega}_1).
		\]
		Since $\pi$ is continuous and open, $\Omega_1(\Omega)$
		is a compact neighborhood of $\Omega$.
		This proves $(ii)$.
	\end{proof}

	\begin{proposition}\label{Proposition K estimate}Let $f$ be a holomorphic newform of weight $k$ and level $q$. Let  $\Omega \subset\mathbb{H}$ be a fixed compact set. For any integer $m \geq 1$, we have
		\begin{equation}
			\|K_{f}\|_{C^m(\Omega)} \ll_{\Omega, k, m} \|K_{f}\|_{L^{1}(Y_0(1))}. 
		\end{equation}
	\end{proposition}
	\begin{proof}
		 Let $g(z, \gamma) = (cz+d)^{-k}f\left(\frac{az+b}{cz+d}\right)$. Let $z_0 \in \Omega$. Applying Lemma \ref{Lemma mean value estimate} for $\Omega_1 = \Omega_1(\Omega)$ in \eqref{Omega1} implies
		\begin{multline}
			(\Im \gamma z_0)^{k}|f(\gamma z_0)|^2 = (\Im z_0)^{k}|g(z_0,\gamma)|^2\\ \ll_{\Omega, k}\int_{\Omega_{1}}|g(z, \gamma)|^2 \dd x\dd y \ll_{\Omega, k}\int_{\Omega_{1}}(\Im \gamma z)^{k}|f(\gamma z)|^2 \frac{\dd x\dd y}{y^2}
		\end{multline}
		since $\Im z_0 \asymp_{\Omega} 1$. %Note that $\int_{Y_{0}(q)}y^{k}|f(z)|^2\frac{\dd x\dd y}{y^2} = 1$. 
 Since $\Omega_1$ is compact, there exist finitely many
		$\delta_1,\ldots,\delta_N\in\Gamma_0(1)$ such that
		\[
		\Omega_1\subset\bigcup_{n=1}^N\delta_n\mathcal F.
		\] 
		Then we obtain
		\[
		K_{f}(z_0) \ll_{\Omega, k}\sum_{\gamma \in \Gamma_0(q)\backslash\Gamma_0(1)}\int_{\Omega_{1}}(\Im \gamma z)^{k}|f(\gamma z)|^2 \frac{\dd x\dd y}{y^2}  \ll_{\Omega, k}\|K_{f}\|_{L^{1}(\mathcal{F})} . 
		\]
		Hence, $\sup\limits_{z \in \Omega}K_{f}(z) \ll_{\Omega,k} \|K_{f}\|_{L^{1}(\mathcal{F})} $. 
		
		%By direct calculation, we have
		%\begin{equation}
		%	\begin{aligned}
			%		\partial_x \left(y^k|g(z,\gamma)|^2\right)
			%		&=
			%		2y^k\Re\left(g'(z,\gamma)\overline{g(z,\gamma)}\right),\\
			%		\partial_y \left(y^k|g(z,\gamma)|^2\right)
			%		&=
			%		ky^{k-1}|g(z,\gamma)|^2
			%		-2y^k\Im\left(g'(z,\gamma)\overline{g(z,\gamma)}\right),\\
			%		\partial_x^2 \left(y^k|g(z,\gamma)|^2\right)
			%		&=
			%		2y^k|g'(z,\gamma)|^2
			%		+2y^k\Re\left(g''(z,\gamma)\overline{g(z,\gamma)}\right),\\
			%		\partial_x\partial_y \left(y^k|g(z,\gamma)|^2\right)
			%		&=
			%		2ky^{k-1}\Re\left(g'(z,\gamma)\overline{g(z,\gamma)}\right)\\
			%		&\quad
			%		-2y^k\Im\left(g''(z,\gamma)\overline{g(z,\gamma)}\right),\\
			%		\partial_y\partial_x \left(y^k|g(z,\gamma)|^2\right)
			%		&=
			%		2ky^{k-1}\Re\left(g'(z,\gamma)\overline{g(z,\gamma)}\right)\\
			%		&\quad
			%		-2y^k\Im\left(g''(z,\gamma)\overline{g(z,\gamma)}\right),\\
			%		\partial_y^2 \left(y^k|g(z,\gamma)|^2\right)
			%		&=
			%		k(k-1)y^{k-2}|g(z,\gamma)|^2\\
			%		&\quad
			%		-4ky^{k-1}\Im\left(g'(z,\gamma)\overline{g(z,\gamma)}\right)\\
			%		&\quad
			%		+2y^k|g'(z,\gamma)|^2\\
			%		&\quad
			%		-2y^k\Re\left(g''(z,\gamma)\overline{g(z,\gamma)}\right)%.
			%	\end{aligned}
		%\end{equation}
		By Leibniz's rule and a straightforward calculation, we get
		\[
		\partial_x^i\partial_y^j\left(y^k|g(z,\gamma)|^2\right)\ll_{\Omega,k,i, j}\sum_{n \leq i+j}|g^{(n)}(z,\gamma)|^2 
		\]
		By Lemma \ref{Lemma mean value estimate}, we get 
		\[
		\|y^k|g(z,\gamma)|^2\|_{C^m(\Omega)} \ll_{\Omega, k,m}  \int_{\Omega_{1}}|g(z,\gamma)|^2 \dd x\dd y \ll_{\Omega,k,m} \int_{\Omega_{1}}(\Im \gamma z)^{k}|f(\gamma z)|^2 \frac{\dd x\dd y}{y^2}.
		\]
		Then $\|K_{f}\|_{C^m(\Omega)} \ll_{\Omega, k,m}\|K_{f}\|_{L^{1}(\mathcal{F})} =  \|K_{f}\|_{L^{1}(Y_0(1))}$.
	\end{proof}
	
	%	\begin{remark}The uniform estimates hold for all modular forms because we don't use any arithmetic information in the proof. For Maass forms, we can replace the mean value formula by elliptic estimates and obtain analogous bounds.
		%	\end{remark}
	\begin{remark}Because we only use the holomorphic property of $f$ in Proposition \ref{Proposition K estimate}, we also obtain
		\begin{equation}\label{Uniform bounds}
			\|K_{f, 2n}\|_{C^m(\Omega)} \ll_{\Omega, k, m,n} \|K_{f, 2n}\|_{L^{1}(Y_0(1))}
		\end{equation}
		where
		\[
		K_{f,2n}(z) = \sum\limits_{\gamma \in \Gamma_0(q)\backslash\Gamma_0(1)}(\Im \gamma z)^{nk}|f(\gamma z)|^{2n}.
		\]
	Now let $\Omega\subset Y_0(1)$ be a fixed compact set.	This implies
		\begin{equation}
			\sup_{z \in \pi_q^{-1}\Omega}	|y^{k/2}f( z)|^{2n} \ll 	\sup_{z \in \Omega}\sum\limits_{\gamma \in \Gamma_0(q)\backslash\Gamma_0(1)}(\Im \gamma z)^{nk}|f(\gamma z)|^{2n} \ll \int_{Y_0(q)}y^{nk}|f(z)|^{2n} \dd \mu z.
		\end{equation}
		Thus, for every integer $n\geq 1$,
		\[
		\sup_{z\in\pi_q^{-1}\Omega}|y^{k/2}f(z)|
		\ll_{\Omega,k,n}
		\left(
		\int_{Y_0(q)}y^{nk}|f(z)|^{2n}\dd\mu z
		\right)^{\frac{1}{2n}}.
		\]	%Take $n =2$. We obtain
		%\[
		%\sup_{z \in \pi_q^{-1}\Omega}|y^{k/2}f( z)| \ll_{\Omega, \Omega_{1}, k}\left(\int_{Y_0(q)}y^{2k}|f(z)|^{4} \dd \mu z \right)^{1/4}.
		%\]
		%Recently, Fischer \cite{fischer2026l4normsautomorphicformsdepth} proved the sharp $L^4$ norm $\int_{Y_0(q)}y^{2k}|f(z)|^{4} \dd \mu z \ll q^{-1+\varepsilon}$. 
		%The expected bounds (under GLH) $\|f\|_{L^4(Y_{0}(1))} \ll q^{-1+\varepsilon}$ imply $\sup\limits_{z \in \pi_{q}^{-1}\Omega}|y^{k/2}f(z)| \ll_{\Omega, \Omega_{1}, k}q^{-1/4+\varepsilon}$ as $q \to +\infty$ which meets the work of Marshall \cite{Marshall} in the depth aspect and the work of Khayutin--Nelson--Steiner \cite{K-N-S} for square-free levels. %The stronger sup norm in the depth aspect established by Hu and Saha \cite{Hu-Saha-depth-sup} which obtained $\sup\limits_{z \in \pi_{q}^{-1}\Omega}|y^{k/2}f(z)| \ll q^{-7/24+\varepsilon}$
	\end{remark}

		\section{\label{sec:3}Proof of Theorem \ref{Theorem effective strong convergence qualitative}}
		In this section, we prove
		Theorem~\ref{Theorem effective strong convergence qualitative}
		by a soft argument, using qualitative QUE
		\eqref{QUE convergence} and
		Proposition~\ref{Proposition K estimate}.
		\begin{proof}[Proof of Theorem \ref{Theorem effective strong convergence qualitative}]
		Choose the fixed compact neighborhoods
		$\Omega_1=\Omega_1(\Omega)$ and $\Omega_2 = \Omega_2(\Omega_1)$ given by
		Lemma~\ref{Lemma only depending on 1} $(ii)$. Note that $\Omega_1$ and $\Omega_2$ depend only on $\Omega$. Moreover, $\dist(\Omega,\partial\Omega_1)>0$ and $\dist(\Omega_1,\partial\Omega_2)>0$. 
		
		We study the family $\{K_f\}\subset C(\Omega_1)$.	From Proposition~\ref{Proposition K estimate},
		$\{K_{f}\}$ is uniformly bounded on $\Omega_1$. Moreover, the family is equicontinuous on $\Omega_1$ because
		the derivatives are also uniformly bounded on $\Omega_2$.
		
		 Suppose that the conclusion fails. 
		%Then there exist
		%$\varepsilon_0>0$, a sequence of levels $q_i\to\infty$,
		%and corresponding newforms $f_i$ such that
		%\begin{equation}
	%		\sup_{z\in\Omega_1}
	%		\left|K_{f_i}(z)-\frac{3}{\pi}\right|
	%		\geq\varepsilon_0
	%	\end{equation}
	%	for every $i$.
	 Without loss of generality, we may assume that  $\{K_{f}\}$ satisfies
		\begin{equation}\label{Large}
				\sup_{z\in\Omega}
			\left|K_{f}(z)-\frac{3}{\pi}\right| \geq \varepsilon_0
		\end{equation}
		for some $\varepsilon_0 >0$. We can use the Arzel\`a--Ascoli theorem
		for $\{K_{f}\}$.
		Consequently, there exists a subsequence
		$\{K_{f_i}\}$ converging uniformly to
		$g\in C(\Omega_1)$ as $q_i\to+\infty$.

		For any
		$\psi\in C_c^\infty(\operatorname{int}\Omega_1)$,
		extended by zero to $Y_0(1)$, we have
		\begin{equation}\label{Subsequence}
			\lim_{q_i\to\infty}
			\int_{\Omega_1}
			\psi(z)\left(K_{f_i}(z)-g(z)\right)
			\dd\mu z=0.
		\end{equation}
		Then
		\begin{equation}
			\begin{aligned}
				\int_{\Omega_1}\psi(z)
				\left(g(z)-\frac{3}{\pi}\right)\dd\mu z
				=
				\int_{\Omega_1}\psi(z)
				\left(g(z)-K_{f_i}(z)\right)\dd\mu z
				+
				\int_{\Omega_1}\psi(z)
				\left(K_{f_i}(z)-\frac{3}{\pi}\right)
				\dd\mu z.
			\end{aligned}
		\end{equation}
		Let $q_i\to+\infty$.
		By \eqref{Subsequence} and QUE \eqref{QUE convergence},
		we get
		\[
		\int_{\Omega_1}\psi(z)
		\left(g(z)-\frac{3}{\pi}\right)\dd\mu z=0
		\]
		for any
		$\psi\in C_c^\infty(\operatorname{int}\Omega_1)$.
		Then $g(z)=\frac{3}{\pi}$ for all
		$z\in\operatorname{int}\Omega_1$
		since $g$ is continuous.
		
		Since $\Omega\subset\operatorname{int}\Omega_1$,
		we obtain
		\begin{equation}\label{Small}
			\begin{aligned}
				\sup_{z\in\Omega}
				\left|K_{f_i}(z)-\frac{3}{\pi}\right|
				&=
				\sup_{z\in\Omega}
				|K_{f_i}(z)-g(z)|\\
				&\leq
				\sup_{z\in\Omega_1}
				|K_{f_i}(z)-g(z)|
				\longrightarrow0
			\end{aligned}
		\end{equation}
		as $q_i\to+\infty$.
		This contradicts \eqref{Large}.
		
		This completes the proof of Theorem \ref{Theorem effective strong convergence qualitative}.
	\end{proof}

	\section{\label{sec:4}Proof of Theorem \ref{Theorem effective strong convergence}}
	In this section, we establish Theorem \ref{Theorem effective strong convergence} by combining Proposition \ref{Proposition K estimate}, the approximation argument and the effective QUE.
	\subsection{Approximate identity}
	In this subsection, we approximate the value of $K_{f}(z)$ by an integral.
	\begin{lemma}\label{Lemma approximate identity}For any fixed $N \geq 2$, there exists $\rho_{N}(x, y) \in C_{c}^{\infty}(\mathbb{R}^2)$ satisfying
		
		$(1)$ $\supp \rho_N \subset \overline{B(0,1)}$.
		
		$(2)$ $\int_{\mathbb{R}^2}\rho_N(x,y)\dd x\dd y = 1$.
		
		$(3)$ For any non-negative integers $i, j$ satisfying $0 < i+j < N$, we have
		\[
		\int_{\mathbb{R}^2}x^{i}y^{j}\rho_N(x,y)\dd x\dd y = 0.
		\]
	\end{lemma}
	\begin{proof}
		First, consider a radial function
		\begin{equation}
			\begin{aligned}
				\rho_0(z)  = \left\{\begin{array}{lr}
					\exp\left(-\frac{1}{1 - |z|^2}\right)   ,&   |z| < 1,\\
					0 ,&   |z| \geq 1.
				\end{array}
				\right.
			\end{aligned}
		\end{equation}
		Let $\widetilde{\rho} = \frac{\rho_0}{\int_{\mathbb{R}^2}\rho_0}$. We have $\int_{\mathbb{R}^2}\widetilde{\rho} = 1$ and $\supp \widetilde{\rho} \subset \overline{B(0,1)}$. Moreover, the smooth function $\widetilde{\rho}$ satisfies $\int_{\mathbb{R}^2}x\widetilde{\rho}(x,y)\dd x\dd y=\int_{\mathbb{R}^2}y\widetilde{\rho}(x,y)\dd x\dd y = 0$.
		
		For $1\leq t \leq N$, take $s_{t} = 2^{-t}$. Moreover, define
		\[
		\widetilde{\rho}_t(z) = s_t^{-2}\widetilde{\rho}\left(\frac{z}{s_t}\right)
		\]
		which satisfies $\int_{\mathbb{R}^2}\widetilde{\rho}_t = 1$. Our aim is to find coefficients $c_t$ such that
		\[
		\rho_N(z) = \sum_{t = 1}^{N}c_t\widetilde{\rho}_t(z)
		\]
		satisfies
		\[
		\int_{\mathbb{R}^2}\rho_N(x,y)\dd x\dd y = 1,\quad 	\int_{\mathbb{R}^2}x^{i}y^{j}\rho_N(x,y)\dd x\dd y = 0
		\]
		for $0 < i+j < N$. By changing variables, we need to choose $c_t$ such that
		\[
		\sum_{t = 1}^{N}c_t = 1, \quad \sum_{t = 1}^{N}c_t s_t^{\ell} = 0
		\]
		for any $0 < \ell < N$. Since the $s_t$ are distinct, this is a Vandermonde system
		and hence has a unique solution $(c_t)_{1\leq t\leq N}$.
		This completes the proof.
	\end{proof}
	
	%There exists a smooth function $\rho(z) = \rho(x,y) \in C_{c}^{\infty}(\mathbb{R}^2)$ such that $\rho(x,y) \geq 0$ and $\int_{\mathbb{R}^2}\rho(x,y) \dd x\dd y = 1$. Furthermore, $\rho(x,y)$ satisfies $\int_{\mathbb{R}^2}x\rho(x,y)\dd x\dd y=\int_{\mathbb{R}^2}y\rho(x,y)\dd x\dd y = 0$. For our aim, we choose
	%\begin{equation}
	%	\begin{aligned}
		%			\widetilde{\rho}(z)  = \left\{\begin{array}{lr}
			%			\exp\left(-\frac{1}{1 - |z|^2}\right)   ,&   |z| < 1,\\
			%			0 ,&   |z| \geq 1.
			%		\end{array}
		%		\right.
		%	\end{aligned}
	%\end{equation}

	Fix $N\geq2$. Let $z_0\in Y_{0}(1)$ be fixed. We choose a representative of $z_0$ in the standard fundamental domain $\mathcal{F}\subset \mathbb{H}$ also denoted by $z_0$. %Let fixed compact sets $\Omega \subset \Omega_{1} \subset Y_0(1)$ satisfy $\dist(\Omega, \partial \Omega_{1})>0$ and $z_0 \in \Omega$.
	%If $z_0$ is not an elliptic point, we can choose a ball $B(z_0,r_0) \subset\Omega_{1}$. 
	For any $0 < r < \frac{1}{2}$, we define
	\[
	h_{r,z_0,N}(z) = \frac{y^2}{r^2}\rho_N\left(\frac{x-x_0}{r}, \frac{y-y_0}{r}\right).
	\]
	Now we define the approximate identity
	\begin{equation}\label{Approximated identity}
		\phi_{r,z_0,N}(z) = \frac{1}{2}\sum\limits_{\gamma \in \Gamma_0(1)}h_{r,z_0,N}(\gamma z)
	\end{equation} 
	which is $\Gamma_0(1)$-invariant.
	%where
	%		\begin{equation}
		%		\begin{aligned}
			%			e_{z_0}  = \left\{\begin{array}{ll}
				%				2,&z_0 = i,\\
				%				3,&z_0 = e^{\frac{2\pi i}{3}},\\
				%				1,&z_0 \neq i, e^{\frac{2 \pi i}{3}}.
				%			\end{array}
			%			\right.
			%		\end{aligned}
		%	\end{equation}
	
	%	We use the local coordinate for $z_0$ which is
	%	\[
	%	\omega_{z_0}(z) = \frac{z - z_0}{z - \overline{z_0}}.
	%	\]
	%	Similarly, take $D(z_0, r_0) = \{z\in \mathbb{H}: |\omega_{z_0}(z)|< r_0\}$. The projection of $D(z_0, r_0)$ into $Y_{0}(1)$ is contained in $\Omega_{1}$ for suitable $r_0$. Let $0 < r < r_0$.  We define
	%	\begin{equation}\label{Approximated identity elliptic}
		%		\phi_{r,z_0}(z) = \frac{e_{z_0}}{4r^2}\left(1 - |\omega_{z_0}(z)|^2\right)^2\rho\left(\frac{\Re \omega_{z_0}(z)}{r}, \frac{\Im \omega_{z_0}(z)}{r}\right) \in C_{c}^{\infty}(Y_{0}(1)).
		%	\end{equation} 
	%	Note that $\int_{Y_0(1)}\phi_{r,z_0}(z)\dd \mu z = 1$ for both \eqref{Approximated identity} and \eqref{Approximated identity elliptic}.

	The family $\{\phi_{r,z_0,N}\}_{r>0}$ is a smooth
	approximate identity of order $N$.

	\begin{lemma}\label{Lemma approximate}
	Let $\Omega\subset\Omega_1\subset Y_0(1)$ be fixed compact sets
	satisfying $\dist(\Omega,\partial\Omega_1)>0$. Let $\Psi(z) \in C^{N}\left(\Omega_{1}\right)$ for $N\geq 2$ and $\Psi(\gamma z) = \Psi(z)$ for any $\gamma \in \Gamma_0(1)$. Then, for all sufficiently small $r>0$, uniformly
		for $z_0\in\Omega$,  we get
		\begin{equation}\label{Equ approximate}
			\int_{Y_0(1)}\phi_{r,z_0,N}(z)\Psi(z)\dd \mu z = \Psi(z_0) + O_{\Omega,\Omega_{1},N}\left(r^N \|\Psi\|_{C^N(\Omega_1)}\right).
		\end{equation}
	\end{lemma}
	\begin{proof}
		Let $\widetilde{\Omega}$ be a fixed compact set of
		representatives of $\Omega$ in $\mathcal F$ 
		 (the closure of $\pi ^{-1} (\Omega) \cap \mathcal F$ ).
		Choose a fixed compact neighborhood
		$\widetilde{\Omega}_1\subset\mathbb H$ of
		$\widetilde{\Omega}$ such that
		\[
		\widetilde{\Omega}\subset\widetilde{\Omega}_1
		\subset\pi^{-1}(\Omega_1)
		\]
		where $\pi$ is the projection $\mathbb{H}\to Y_0(1)$.
		
		By the definition of $\phi_{r,z_0,N}(z)$ and the unfolding trick, the left-hand side is
		\[
		\int_{\mathbb{H}}\frac{1}{r^2}\rho_N\left(\frac{x-x_0}{r}, \frac{y-y_0}{r}\right)\Psi(x,y)\dd x\dd y.
		\]
		By a change of variables, we get
		\[
		\int_{\mathbb{H}}\frac{1}{r^2}\rho_N\left(\frac{x-x_0}{r}, \frac{y-y_0}{r}\right)\Psi(x,y)\dd x\dd y = \int_{\mathbb{R}^2}\rho_N(u,v)\Psi(x_0 + ru, y_0 +rv) \dd u\dd v.
		\]
		By Taylor expansion, for $z_0\in \widetilde \Omega, (u,v)\in \overline {B(0,1)}$ and  $0 <r < \frac{\dist(\widetilde{\Omega}, \partial \widetilde{\Omega_{1}})}{2}$, we have
		\[
		\Psi(x_0 + ru, y_0 +rv) = \Psi(x_0, y_0) + \sum_{1\leq \alpha_1 +\alpha_2 \leq N-1}\frac{(\partial^{\alpha_1}_x\partial^{\alpha_2}_y\Psi)(x_0 , y_0)}{\alpha_1!\alpha_2!}(ru)^{\alpha_1}(r v)^{\alpha_2} + R(u,v)
		\]
		where $R(u,v) \ll_N  r^N \|\Psi\|_{C^N(\widetilde{\Omega}_1)}\ll_{\Omega, \Omega_1,N}  r^N \|\Psi\|_{C^N(\Omega_1)}$. Here, $\|\Psi\|_{C^N(\Omega_1)}$ denotes the supremum norms of
		$\Psi$ and its partial derivatives up to order $N$, evaluated
		on a fixed compact lift of $\Omega_1$ to $\mathbb{H}$. By Lemma \ref{Lemma approximate identity},
		\[
		\int_{\mathbb R^2}
		u^{\alpha_1}v^{\alpha_2}\rho_N(u,v)
		\dd u\dd v=0
		\]
		whenever
		$0<\alpha_1+\alpha_2<N$.
		
		This completes the proof.
		
		%If $z_0 = i$ or $e^{\frac{2\pi i}{3}}$, we use $z = x+iy = \frac{z_0-\overline{z_0}\omega}{1 - \omega}$, $\omega = u + iv$. Then $\frac{\dd x\dd y}{y^2} = \frac{4\dd u\dd v}{(1-|\omega|^2)^2}$. Hence, we get
		%\[
		%	\int_{Y_0(1)}\phi_{r,z_0}(z)\Psi(z)\dd \mu z = \int_{\mathbb{R}^2}\frac{1}{r^2}\rho\left(\frac{u}{r}, \frac{v}{r}\right)\Psi(\frac{z_0-\overline{z_0}(u+iv)}{1 - (u+iv)})\dd u\dd v.
		%\]
		%Using the Taylor expansion again completes the proof. 
	\end{proof}
	%\begin{remark}\label{Remark better smooth kernel}By choosing a better smooth function $\rho$ satisfying $\int_{\mathbb{R}^2}x^i y^j\rho(x,y)\dd x\dd y= 0$ for any non-negative integers $0<i +j \leq N$, we can improve the error term in the approximation by $O\left(r^{N}\|\Psi\|_{C^{N}(\Omega_1)}\right)$.
	
	%\end{remark}

	\subsection{Effective QUE}
	Let $C_c^\infty(Y_{0}(1))$ be the space of compactly supported, infinitely differentiable functions
	on $Y_{0}(1)$. Let $\mathbb{N}$ denote the set of positive integers. Given $M \geq 1$, let
	$C_c^\infty(Y_{0}(1),M)$ equal
	\begin{equation}
		\left\{
		\psi \in C_c^\infty(Y_{0}(1)) :
		\text{ if } a,b \in \mathbb{N}\cup\{0\}, \text{ then }
		\sup_{z\in Y_{0}(1)}
		\left|
		y^{\max\left(a+b,\frac12\right)}
		\frac{\partial^a}{\partial x^a}
		\frac{\partial^b}{\partial y^b}
		\psi(z)
		\right|
		\ll_{a,b} M^{a+b}
		\right\}.
	\end{equation}
	We recall the following effective QUE estimate from \cite{Wattanawanichkul}.
	\begin{lemma}[Effective QUE]\label{Lemma EQUE}
		Let $q\geq 1$ be an integer, and let $q_0$ be the largest squarefree
		divisor of $q$. Let $k\geq 2$ be an even integer. Let $f$ be
		a	holomorphic newform of weight $k$, level $q$, and trivial nebentypus normalized by $\int_{Y_0(q)}y^k|f(z)|^2\dd\mu z=1$.
		Let $F_k(z) = y^{k/2}f(z)$. Let
		$		\theta\in[0,7/64]
		$
		denote the best bound towards the generalized Ramanujan conjecture
		for Hecke--Maass cusp forms. If $\varepsilon>0$, $M\geq 1$, and
		$\psi\in C_c^\infty(Y_{0}(1),M)$, then
		\[
		\left\langle \psi,|F_k|^2\right\rangle_q
		-
		\frac{3}{\pi}
		\langle\psi,1\rangle_1
		\ll_{\varepsilon}
		M^4
		\left(\frac{q}{q_0}\right)^{
			-\alpha+\varepsilon}
		(\log kq)^{
			-\beta+\varepsilon}.
		\]
		Here $\alpha = \frac{1}{12}(2\sqrt{3}-3)(1-2\theta)$ and $\beta = \frac{7}{2}-2\sqrt{3}$.
	\end{lemma}
	
	\begin{lemma}\label{Lemma shrinking strength}Let $\Omega \subset \Omega_{1} \subset Y_{0}(1)$ be fixed compact sets satisfying $\dist(\Omega, \partial \Omega_{1})>0$. For $z_0 \in \Omega$, $\phi_{r,z_0,N}$ is defined by \eqref{Approximated identity}. Then
		\[
		r^2\phi_{r,z_0,N}(z)\in C_{c}^{\infty}(Y_{0}(1), M)
		\]
		where $M \asymp_{\Omega, \Omega_1,N} r^{-1}$.
	\end{lemma}
	\begin{proof}The assertion follows from the Leibniz formula and direct differentiation.
	\end{proof}
	\subsection{Proof of Theorem \ref{Theorem effective strong convergence}}
	
	\begin{proof}[Proof of Theorem \ref{Theorem effective strong convergence}]
		Choose the compact neighborhood $\Omega_1=\Omega_1(\Omega)$
		given by Lemma~\ref{Lemma only depending on 1} $(ii)$. Hence,
		\[
		\|K_{f}\|_{C^N(\Omega_1)} \ll_{\Omega, k, N} 1
		\]
		by  Proposition \ref{Proposition K estimate} and $\int_{Y_{0}(q)}y^{k}|f(z)|^2 \dd\mu z = 1$.
		
		Take $\Psi(z) = K_{f}(z)$ in Lemma \ref{Lemma approximate} and $z_0 \in \Omega$. Then
		\[
		\int_{Y_{0}(1)}\phi_{r,z_0,N}(z)K_f(z)\dd \mu z = K_{f}(z_0) + O_{\Omega,k,N}\left(r^N \|K_{f}\|_{C^N(\Omega_1)}\right).
		\]
	 By effective QUE, we have
		\begin{equation}
			\begin{aligned}
				K_{f}(z_0) - \frac{3}{\pi} &= \int_{Y_{0}(1)}\phi_{r,z_0,N}(z)K_f(z)\dd \mu z - \frac{3}{\pi}\int_{Y_{0}(1)}\phi_{r,z_0,N}(z)\dd \mu z + O_{\Omega,k, N}\left(r^N \right)\\
				& = O_{\Omega,k,N,\varepsilon}\left(r^{-6}	\left(\frac{q}{q_0}\right)^{
					-\frac{1}{12}(2\sqrt{3}-3)(1-2\theta)+\varepsilon}(\log q)^{-(\frac{7}{2}-2\sqrt{3}) +\varepsilon}   + r^N \right)
			\end{aligned}
		\end{equation}
		Taking $r =\left(\left(\frac{q}{q_0}\right)^{
			-\frac{1}{12}(2\sqrt{3}-3)(1-2\theta)+\varepsilon}(\log q)^{-(\frac{7}{2}-2\sqrt{3}) +\varepsilon}\right)^{\frac{1}{N+6}}$ and choosing $N$ sufficiently large (some $N(\varepsilon)$ such that $\frac{N(\varepsilon)}{N(\varepsilon)+6} \geq 1 -\varepsilon$ for arbitrary fixed $\varepsilon >0$) implies Theorem \ref{Theorem effective strong convergence}.
	\end{proof}

		\section*{Acknowledgements}
		
		The authors would like to thank Prof. Bingrong Huang for his encouragement. They also want to thank Ze\'ev Rudnick for his helpful comments and discussions. %He also thanks the referees for their constructive comments.

	%	\addcontentsline{toc}{section}{}
	
	%	\phantomsection
	
	%	\bibliographystyle{plain}
	%	\bibliographystyle{alpha}
	%	\bibliographystyle{unsrt}
	
	%	\bibliography{IEEEexample}

\end{document}